\documentclass[11pt,reqno]{amsart}
\usepackage{fontspec}
\usepackage{unicode-math}
\IfFileExists{fonts/google-sans/GoogleSans_17pt-Regular.ttf}{%
  \setmainfont{NotoSerif-Regular.ttf}[
    Path=fonts/noto-serif/,
    ItalicFont=NotoSerif-Italic.ttf,
    BoldFont=NotoSerif-Bold.ttf,
    BoldItalicFont=NotoSerif-BoldItalic.ttf]
  \setsansfont{GoogleSans_17pt-Regular.ttf}[
    Path=fonts/google-sans/,
    BoldFont=GoogleSans_17pt-SemiBold.ttf]
}{%
  \setmainfont{NotoSerif-Regular.ttf}[
    ItalicFont=NotoSerif-Italic.ttf,
    BoldFont=NotoSerif-Bold.ttf,
    BoldItalicFont=NotoSerif-BoldItalic.ttf]
  \setsansfont{NotoSans-Regular.ttf}[BoldFont=NotoSans-SemiBold.ttf]
}
\usepackage[a4paper,hmargin=30mm,vmargin=26mm]{geometry}
\usepackage{etoolbox}
\usepackage[hidelinks]{hyperref}
\hypersetup{pdftitle={A compact separation gap in Brendle’s model},
  pdfauthor={Lia Yoffe}}

\makeatletter
\renewcommand{\@settitle}{\begin{center}
  \sffamily\bfseries\fontsize{16}{20}\selectfont\@title\par
\end{center}}
\renewcommand{\section}{\@startsection{section}{1}{\z@}
  {1.05\baselineskip \@plus 2pt}{.45\baselineskip}
  {\normalfont\sffamily\large\bfseries\raggedright}}
\renewcommand{\subsection}{\@startsection{subsection}{2}{\z@}
  {.85\baselineskip \@plus 2pt}{.25\baselineskip}
  {\normalfont\sffamily\bfseries\raggedright}}
\renewcommand{\@secnumfont}{\bfseries}
\patchcmd{\abstract}{\scshape}{\sffamily\bfseries}{}{}
\patchcmd{\@maketitle}{\dimen@34\p@}{\dimen@20\p@}{}{}
\AtBeginEnvironment{proof}{\@beginparpenalty=10000\relax}
\renewcommand{\ps@headings}{\ps@empty
  \def\@evenhead{\normalfont\sffamily\scriptsize
    \rlap{\thepage}\hfil\leftmark\hfil}
  \def\@oddhead{\normalfont\sffamily\scriptsize
    \hfil\rightmark\hfil\llap{\thepage}}
  \let\@mkboth\markboth}
\makeatother
\newtheoremstyle{result}{}{}{\itshape}{}{\sffamily\bfseries}{.}{.5em}{}
\newtheoremstyle{illustration}{}{}{}{}{\sffamily\bfseries}{.}{.5em}{}
\theoremstyle{result}
\newtheorem{theorem}{Theorem}[section]
\newtheorem{lemma}[theorem]{Lemma}
\newtheorem{corollary}[theorem]{Corollary}
\theoremstyle{illustration}

\newtheorem{definition}[theorem]{Definition}
\newcommand{\A}{\mathcal A}
\newcommand{\K}{\mathcal K}
\newcommand{\qz}{\mathfrak q_0}
\newcommand{\cc}{\mathfrak c}
\newcommand{\U}{\mathcal U}
\newcommand{\supp}{\operatorname{supp}}
\newcommand{\st}{\operatorname{st}}
\newcommand{\Inc}{\operatorname{Inc}}
\newcommand{\res}{\mathbin{\upharpoonright}}
\newcommand{\catn}{\mathbin{{}^{\frown}}}
\newcommand{\frc}{\Vdash}
\newcommand{\mix}{\mathsf{D}}
\newcommand{\QQ}{\mathbb Q}
\newcommand{\ap}{\mathfrak{ap}}
\newcommand{\qone}{\mathfrak q_1^{T_1}}
\newcommand{\qtwo}{\mathfrak q_2^{T_2}}
\newcommand{\Hit}{\operatorname{Hit}}
\title{A compact separation gap in Brendle's model}
\author{\NoCaseChange{Lia Yoffe}}
\date{13 December 2026. Preprint}
\thanks{Generative AI tools, including OpenAI's GPT-6.3 Astra, helped search
the literature, develop the proofs (including the refinement argument in
Sections~3--5), and draft and revise the manuscript. Further runs of these
tools checked the arguments internally. This preprint has not been
independently refereed.}

\begin{document}
\begin{abstract}
In Brendle's model every set of \(\aleph_1\) reals is a \(Q\)-set.
We construct a set \(A\) of \(\aleph_1\) points in Cantor space and
a family of \(\aleph_1\) compact sets disjoint from \(A\) such that
every \(F_\sigma\) set containing \(A\) meets a member of the family.
Thus Banakh's compact separation cardinal satisfies
\(k_1=\aleph_1<\mathfrak q_0=\mathfrak c=\aleph_2\), answering his
question on the consistency of strict inequality.
We take \(A\) to be the ground-model members of a free ultrafilter
and prove a preservation theorem for finite support iterations of
Brendle's forcing. In the same model the least size of a
second-countable space with a subset that is not \(F_\sigma\) is
\(\aleph_1\) for \(T_1\) spaces and \(\aleph_2\) for Hausdorff spaces.
\end{abstract}
\maketitle

\section{The separation problem}

Identify \(C=2^\omega\) with \(\mathcal P(\omega)\).
A set \(X\subseteq C\) is a \emph{\(Q\)-set} if for each \(Y\subseteq X\)
there is an \(F_\sigma\) set \(H\subseteq C\) with \(Y=H\cap X\).
Write \(\qz\) for the least size of a set which fails this condition.
This gives the same cardinal as the real-line definition. Indeed, any
set of fewer than \(\cc\) reals avoids a countable dense set and embeds
in \(C\) by its cuts on that set. Conversely \(C\) embeds in the line.
Both definitions give cardinals at most \(\cc\) by counting codes.

Let \(k_1\) be the least infinite cardinal \(\kappa\) for which there
are \(A\subseteq C\) and a family \(\K\) of compact subsets of \(C\),
both of size at most \(\kappa\), such that \(A\cap\bigcup\K=\varnothing\)
and no disjoint \(F_\sigma\) sets contain \(A\) and \(\bigcup\K\),
respectively. This is Banakh's \(\mathfrak q_1\) in
\cite[Problem~1]{banakh}, since \(F_\sigma\) and \(\sigma\)-compact
coincide in \(C\). A non-\(Q\)-set split into a relatively
non-\(F_\sigma\) subset and its complement gives \(k_1\le\qz\) by
taking singletons on the compact side. Banakh asked whether this
inequality can be strict.

\begin{theorem}\label{thm:main}
If ZFC is consistent, so is ZFC together with
\[
                   k_1=\aleph_1<\qz=\cc=\aleph_2 .
\]
This holds in the length \(\omega_2\) model of
Brendle \cite[Theorem~2.4]{brendle} over GCH.
\end{theorem}

Brendle constructed this model to separate Dow's principle from
the almost disjointness principle \cite[Theorem~2.4]{brendle}.
Every set of \(\aleph_1\) reals in that model is a \(Q\)-set by
\cite[Lemma~1.1]{brendle}, where \(\mathfrak q\) denotes our
\(\qz\). The distinction relevant here is between prescribing
the trace of an \(F_\sigma\) set on the reals of an intermediate
model and keeping it disjoint from a compact set in the final
model. A tree coding the compact set may acquire new branches.
We give a family of trees for which every final \(F_\sigma\)
cover of the specified points meets the body of some tree.

For \(y\in C\) and \(N<\omega\) put
\[
   K(y,N)=\{z\in C:z\cap y\cap[N,\infty)=\varnothing\}.
\]
In a forcing extension this formula defines the \emph{whole} compact
set there, including its new points. Our preservation result concerns
even a single \(F_\sigma\) hull.

\begin{theorem}\label{thm:preservation}
Let \(P\) be a finite support iteration of the forcings
\(\QQ(\A)\) of Section~\ref{sec:forcing}.
The almost disjoint family at any stage may depend on
the preceding generic. In \(V\) let \(A\subseteq C\) be nonmeagre
in every nonempty open subset of some cylinder of length \(N\).
In \(V^P\), for every \(F_\sigma\) set \(H\) containing all the old
points of \(A\), there exists a set \(M\in V\) meagre in \(V\) such that
\[
      \{y\in C^V:H\cap K(y,N)=\varnothing\}\subseteq M .
\]
\end{theorem}

Every nonmeagre \(A\) admits such a cylinder for some \(N\), as
recalled below. In particular \(H\) meets \(K(y,N)\) for some
\(y\in A\). The exceptional set itself may be new. Its meagre
bound belongs to the ground model.

\begin{proof}[Proof of Theorem~\ref{thm:main} from Theorem~\ref{thm:preservation}]
In a model of GCH take a free ultrafilter \(\U\) on \(\omega\).
It is nonmeagre as a subset of \(C\), since complementation is a
homeomorphism taking it onto its complement and \(C\) is Baire.
Since \(\U\) is invariant under finite changes, it is nonmeagre
in every cylinder. Indeed, finitely many changes of the initial
bits carry any one cylinder onto all the cylinders of its length.
In the extension use
\[
                A=\U^V,\qquad \K=\{K(y,0):y\in\U^V\}.
\]
Any two old members of \(\U\) have infinite intersection.
Consequently \(A\) misses \(\bigcup\K\) in the extension. In \(V\),
\(\U\) has size \(\aleph_1\) by nonmeagreness and CH. The iteration
is ccc, and \(y\) is determined by \(K(y,0)\), whose largest element
is \(\omega\setminus y\). Thus both \(A\) and \(\K\) have size
\(\aleph_1\). Theorem~\ref{thm:preservation}
with \(N=0\) rules out even an \(F_\sigma\)
set covering \(A\) and missing \(\bigcup\K\). Countable families
on both sides admit the indicated covers by taking the sets themselves.
This gives \(k_1=\aleph_1\). Section~\ref{sec:book} recalls why the
bookkeeping gives \(\qz=\cc=\aleph_2\).
\end{proof}

The same proof gives \(k_1\le(\operatorname{non}(\mathcal M))^V\)
after any iteration in Theorem~\ref{thm:preservation}, where
\(\operatorname{non}(\mathcal M)\) is the least size of a nonmeagre
set. Indeed, take a ground-model nonmeagre set of that size. Either
its part in \(\U\) is nonmeagre, or the pointwise complements of its
part outside \(\U\) form a nonmeagre subset of \(\U\). Close the
chosen subset under finite changes and use it on both sides in
place of \(\U\).

We index conditions by two sets of reals and keep each condition on
one side compatible with every condition on the other. For a closed piece covering
a point \(x\), avoidance of \(K(y,N)\) gives a finite bound by which
\(x\) and \(y\) must share a \(1\) at or beyond \(N\). We arrange their initial segments
to contradict that bound. The main task is to decide the piece and
the bound while preserving this freedom to extend initial segments.
At a successor stage we use two copies of the family on the right
to find a common next entry for the stems. A countable covering
argument then lets us follow a single left input through a descent
in the ordinals. Section~\ref{sec:book} verifies the bookkeeping.
Section~\ref{sec:patterns} strengthens Brendle's twisted-pair
construction under the hypothesis that there is a Luzin set of size
\(\aleph_1\). Section~\ref{sec:top} applies the compact obstruction
to questions of Banakh and Bazylevych \cite[Problem~11]{bbz}
and Rodrigues \cite[Problem~34]{rod}.

\section{Forcing and the two sets of inputs}\label{sec:forcing}

Write \(\Inc\) for the set of strictly increasing finite sequences
in \(\omega\). For an almost disjoint family
\(\A\subseteq[\omega]^\omega\), Brendle's forcing
\(\QQ(\A)\) \cite[Section~2]{brendle} consists of triples \((s,h,F)\)
with \(s\in\Inc\), \(h:\Inc\to\omega\), \(F\in[\A]^{<\omega}\) and
\(h(s\res i)=s(i)\) for \(i<|s|\). The order is
\[
 (t,g,E)\le(s,h,F)\quad\Longleftrightarrow\quad
 t\supseteq s,\quad g\ge h,\quad E\supseteq F,\quad
 (\forall i\in[|s|,|t|))\ t(i)\notin\bigcup F .
\]
We use members of the family in place of their indices.
Say that \(t\supseteq s\) is \emph{reachable} from \((s,h,F)\)
if it occurs as the stem of an extension. This is equivalent to
\[
 t(i)\ge h(t\res i)\quad\text{and}\quad
 t(i)\notin\bigcup F\qquad (|s|\le i<|t|).
\]
Indeed, one need only change \(h(t\res i)\) to \(t(i)\) at these indices.
Conditions with the same stem have a common extension with that stem,
obtained by taking the pointwise maximum of the functions and the
union of the finite sets. In particular the forcing is
\(\sigma\)-centred. We call the elements of \(F\) \emph{guards}.

Fix a finite support iteration
\(\langle P_\xi,\dot Q_\xi:\xi<\lambda\rangle\)
with \(P_\xi\frc\dot Q_\xi=\QQ(\dot{\A}_\xi)\).
The iterand is computed in the intermediate extension, using all
functions \(h:\Inc\to\omega\) there.
Each \(P_\beta\) is ccc by the finite support
iteration theorem. We use finite domains as supports, permitting an
explicit trivial coordinate and retaining listed coordinates under
extension. A condition \(p\in P_\beta\) is \emph{determined} if
\(p\res\xi\) decides the stem of \(p(\xi)\) for each \(\xi\in\supp p\).
Let \(\st(p)\) be this finite partial map on \(\beta\).
Determined conditions are dense. To decide a stem use a stronger
prefix, working downwards from the largest undecided coordinate.
This can introduce undecided coordinates only at strictly smaller
ordinals. The process therefore terminates.

If the maps \(\st(p)\) and \(\st(q)\) agree on their common domain,
there is a determined common extension on the union of their supports
with stem map \(\st(p)\cup\st(q)\). Work upwards through the union.
At a shared coordinate the common prefix forces equality of the stems,
so we may name the same-stem extension described above.

Fix \(N<\omega\). For \(d\ge1\), a cylinder in \(C^d\) of length \(l\ge N\) prescribes the
first \(l\) bits of each component. Cylinders \(U\subseteq C^d\)
and \(W\subseteq C^e\) of the same length are \emph{compatible} if
no prescribed bit is \(1\) both in some component of \(U\) and in
some component of \(W\) at the same index in \([N,l)\). On refining one cylinder,
we can extend the other to the new length by zeros. We impose no
restriction on the bits beyond the prescribed length.

A subset of a cylinder is \emph{everywhere nonmeagre} there if its
intersection with each nonempty open subcylinder is nonmeagre.
All category assertions refer to the ambient finite power of \(C\)
in \(V\). We use the following facts even for sets without the Baire
property.
\begin{enumerate}
\item A nonmeagre set is everywhere nonmeagre on some smaller cylinder
after restriction. Indeed, the union of the basic open sets where its
trace is meagre meets it in a meagre set. The closed complement of
that union must have interior.
\item An everywhere nonmeagre set remains so on any subcylinder after
restriction, and also after deletion of a meagre set. For a map into a
countable set we may restrict to one nonmeagre fibre and localise as
in the first assertion.
\item Products of everywhere nonmeagre subsets of cylinders are
everywhere nonmeagre in the product cylinder. Projections of an
everywhere nonmeagre subset of a product cylinder are everywhere
nonmeagre in the corresponding cylinders.
\end{enumerate}
For the product assertion use only that a meagre set has meagre
sections off a meagre exceptional set. For a closed nowhere dense set,
the points whose section contains a fixed basic open set form a closed
nowhere dense set. Taking countable unions gives the assertion for
meagre sets. For the projection assertion, the product of a meagre
set with the whole other space is meagre.

\begin{definition}\label{def:system}
A \emph{system at \(\beta\)} consists of compatible cylinders \(U,W\),
everywhere nonmeagre sets \(X\subseteq U\), \(Y\subseteq W\), and
families of determined conditions
\[
        (p_x:x\in X),\qquad (q_y:y\in Y)
        \quad\text{in }P_\beta .
\]
For every \(x\in X\) and \(y\in Y\), the two stem maps must agree on
their common domain. We require no agreement within one side.
A \emph{refinement} shrinks the cylinders and the two sets, and
strengthens the conditions pointwise on the retained inputs, subject
to the same requirements. Stems may grow and supports may acquire
new coordinates. The dimensions \(d,e\) stay fixed.
\end{definition}

No regularity of the assignments \(x\mapsto p_x\) and \(y\mapsto q_y\)
is assumed. When localising on one side we restrict the other side to the
cylinder extended by zeros. This alone preserves a system.
We often keep the notation for its restrictions.

\begin{theorem}[Refinement]\label{thm:refine}
For each \(\beta\le\lambda\) and each \(N<\omega\), the following
assertion \(\mix_\beta\) holds for all positive finite dimensions.
Given a system at \(\beta\), choose either side, say the left, and
for each \(x\in X\) a dense open set \(D_x\) below \(p_x\) in \(P_\beta\).
There is a refinement in which the condition at each retained \(x\)
belongs to \(D_x\).
\end{theorem}

The dense sets need not come from a single name. In particular, we
may decide the value of an ordinal name separately
at each input, with the name itself allowed to depend on the input.
When the decided values lie in a common countable set we can then
make them constant by restriction. We first derive the preservation
theorem to make clear which decisions are needed.

\begin{proof}[Proof of Theorem~\ref{thm:preservation} from Theorem~\ref{thm:refine}]
Let \(p\in P_\lambda\) force that a sequence
of closed sets \((\dot L_i:i<\omega)\) has union \(\dot H\)
containing \(\check A\). In \(V\) form
\[
  M=\{y\in C:(\exists q\le p)\ q\frc\dot H\cap K(y,N)=\varnothing\}.
\]
By definition \(p\) forces the exceptional set in the theorem to be
contained in \(\check M\). Suppose \(M\) is nonmeagre in \(V\).
Choose a determined witness \(q_y\) for each \(y\in M\). We can
restrict to a nonmeagre subset on which any two of their stem maps
agree on common coordinates. To see this, inject the union of their
finite supports into \(C\), possible since there are at most \(\cc^V\)
inputs. List each support in increasing order and give its coordinates
pairwise disjoint basic clopen neighbourhoods of their images.
There are countably many possibilities for this list of clopens
together with the corresponding list of stems. Keep one nonmeagre
fibre. A common coordinate must now occur in the same position.

Localise these right inputs to an everywhere nonmeagre set in a
cylinder of length \(l\ge N\). On the left take the cylinder of
length \(N\) from the hypothesis and extend it by zeros to length
\(l\). Use the points of \(A\) there, giving each the same condition,
any one of the retained \(q_y\)'s. This is a system in dimensions
\(1,1\), with every condition extending \(p\).

Apply \(\mix_\lambda\) on the left to decide, for each \(x\), an
\(i\) with \(x\in\dot L_i\). Restrict to one common \(i\).
For each \(y\) on the right the condition there forces
\[
      (\exists m>N)(\forall z\in\dot L_i)
                  \ z\cap y\cap[N,m)\ne\varnothing .
\]
Indeed the clopen sets defined by the displayed intersection condition
increase with \(m\) and cover the compact set \(\dot L_i\).
Apply \(\mix_\lambda\) on the right to decide such an \(m\) at each
\(y\), and restrict to one common \(m\).

Extend both cylinders by zeros if necessary to reach length at least
\(m\). Pick \(x,y\) from the retained sets. A common extension of
their conditions forces \(x\cap y\cap[N,m)\ne\varnothing\).
The prescribed bits of these ground-model points give the opposite
conclusion. Thus \(M\) is meagre. The argument used an arbitrary
name for the closed pieces in \(P_\lambda\) itself, so it applies
to every \(F_\sigma\) code in the final extension.
\end{proof}

\section{Separating supports and covering the inputs}\label{sec:templates}

In this section fix \(\beta\). For a set of at most \(\cc^V\) support
coordinates we use an injection \(a\) into \(C\) to record information
about a coordinate \(\xi\) by a finite prefix of \(a(\xi)\).
A restriction changes
only the sets of inputs and the cylinders, keeping the old conditions
on the retained inputs.

\begin{lemma}\label{lem:separate}
Suppose \(X,Y\) are as in Definition~\ref{def:system} and
\(f:X\to C\), \(g:Y\to C\). If every fibre of \(f\) is meagre,
or if \(f[X]\cap g[Y]=\varnothing\), we can restrict the two sides
so that the ranges lie in disjoint clopen sets.
\end{lemma}
\begin{proof}
If \(f\) has a nonmeagre fibre over \(b\), only the disjoint-range
case applies. Restrict to that fibre and localise. On the right
\(g\) avoids \(b\). Some clopen subset of \(C\setminus\{b\}\)
has nonmeagre inverse image, since countably many such sets cover
the complement. Restrict to this inverse image and localise.

Otherwise there are two disjoint clopen sets \(H_0,H_1\) each having
nonmeagre inverse image under \(f\). Indeed, if every finite level
had a unique cylinder with nonmeagre inverse image, these cylinders
would determine a point whose fibre contains all of \(X\) except a
meagre set. Localise each inverse image separately on a subcylinder
of the left cylinder, extending the shorter by zeros to a common
length \(l\). Extend the right cylinder by zeros to length \(l\).
There choose one of \(H_0,H_1,C\setminus(H_0\cup H_1)\) with
nonmeagre inverse image under \(g\), and localise on the right.
Use a left choice disjoint in value from the chosen right piece and
extend its cylinder by zeros to the new length. The two cylinders
are compatible, and both retained sets are everywhere nonmeagre.
\end{proof}

We will also use two simple restrictions within a single side.
For finitely many arbitrary maps, choose a nonmeagre subset on which
the maximum possible number of these maps is constant. Localise on
that subset. Each remaining map has meagre fibres there, since
otherwise one more map could be made constant.

For a family of determined conditions on one side we may arrange that
\emph{any two} stem maps on that side agree on common coordinates.
Use the countable partition by lists of disjoint clopen neighbourhoods
and stems from the proof of Theorem~\ref{thm:preservation}, with
an injection on the union of the supports in the family. This
restriction uses no forcing hypothesis.

The successor argument will lower an ordinal attached to each
surviving left input. One successful refinement at each step would
not suffice, since a decreasing sequence of everywhere nonmeagre
sets may have empty intersection. The following lemma lets us keep
one input through all the steps.

\begin{lemma}[Countable cover]\label{lem:cover}
Fix a system at \(\beta\). For each \(k<\omega\) let \(R_k(x,u)\) and
\(S_k(y,v)\) be arbitrary predicates on a single input and a
determined \(P_\beta\)-condition on its side. Call a refinement
successful if, for some common \(k\), all its left pairs \((x,u_x)\)
satisfy \(R_k\) and all its right pairs \((y,v_y)\) satisfy \(S_k\).
If every refinement has a successful further refinement, there is a
countable family of successful refinements whose left sets cover
\(X\) modulo a meagre set.
\end{lemma}
\begin{proof}
We shall encode the possible conflicts between left and right
witnesses by countably many records. For this we need a set
\(I\subseteq\beta\) of size at most \(\cc^V\) such that we can
arrange for all shared coordinates to lie in \(I\).
If \(|\beta|\le\cc^V\), take \(I=\beta\). We describe the reduction
for longer iterations first.

For each \(x,k\), consider the family \(\mathcal W\) of all
determined \(u\le p_x\) satisfying \(R_k(x,u)\), and similarly for
each \(y,k\) on the right. There are at most \(\cc^V\) such families.
Let \(I_0\) be the union of the supports of the original system. Given
\(I_n\), for every such \(\mathcal W\) and every finite partial map
\(s:I_n\rightharpoonup\Inc\), consider the family
\[
    \{\supp w\setminus\operatorname{dom}s:
                          w\in\mathcal W,\ \st(w)\supseteq s\}.
\]
If there is a subset of \(\beta\) of size at most \(\cc^V\) meeting
every set in this family, choose one. Let \(I_{n+1}\) be the union
of \(I_n\) and all the sets chosen at this step. At each
step there are at most \(\cc^V\) choices to make, so
\(I=\bigcup_{n<\omega} I_n\) has size at most \(\cc^V\).

The resulting \(I\) has the following property. If
\(s=\st(u)\res I\) for some \(u\in\mathcal W\), then for
every \(Z\subseteq\beta\) of size at most \(\cc^V\) there exists
\(w\in\mathcal W\) with the same restriction \(s\) and
\((\supp w\setminus I)\cap Z=\varnothing\).
Indeed, take \(n\) with \(\operatorname{dom}s\subseteq I_n\).
The displayed family could not have had a meeting set of size at
most \(\cc^V\), since the one chosen would be contained in \(I\)
and would miss \(\supp u\setminus\operatorname{dom}s\). Thus some
member misses \(I\cup Z\), as desired. When \(I=\beta\) the
property holds with \(w=u\).

In either case fix an injection \(a:I\to C\). For the records
use only the stem maps restricted to \(I\).
In any successful refinement fix the witness \(k\). By restriction
fix on each side the size of the support inside \(I\) and the list
of stems there in increasing order of coordinates. For each left and
right position with different stems, the
ranges of the corresponding \(a(\xi)\)'s are disjoint, by the
requirement on the two sides of a system. Apply
Lemma~\ref{lem:separate} to each such pair in turn. This uses only
finitely many restrictions, so success for the same \(k\) is preserved.

Record the resulting cylinders, \(k\), the two lists of stems and,
for each position, the intersection of its clopen constraints (all of
\(C\) if there are none). There are only countably many possible
records. Any left and right conditions fitting one record agree in
stem on shared coordinates in \(I\). Indeed, positions with different stems
have disjoint allowed sets of coordinate images.

For each record obtained in this way take \emph{all} original inputs
\(x\) in its left cylinder admitting some determined \(u\le p_x\)
which fits the left list and clopen constraints and satisfies
\(R_k(x,u)\). Do the same on the right with \(S_k\). These enlarged
sets are everywhere nonmeagre in their cylinders, as they contain the
sets witnessing the record. Choose one witness at each input. If
\(I\ne\beta\), go through the at most \(\cc^V\) inputs on both sides
and replace each witness within its family \(\mathcal W\), retaining
the same stem map on \(I\) and avoiding outside \(I\) all supports
already used in this recursion. This is possible by the preceding
observation. Now all shared coordinates are in \(I\), where the
clopen constraints guarantee agreement. The predicates involve only
one input and its own condition, so this is a successful refinement.

Take one such enlarged refinement per record. If the uncovered
part of \(X\) were nonmeagre, localise on it and
extend the other cylinder by zeros. By hypothesis there is a
successful further refinement. Its restriction as above yields a
record whose enlarged left set contains some of the uncovered part,
a contradiction.
\end{proof}

\section{The induction at limit stages}\label{sec:limit}

We prove Theorem~\ref{thm:refine} by induction on \(\beta\),
simultaneously for all dimensions and all \(N\). The assertion at
\(0\) is immediate. Suppose \(\beta\) is a limit, with the left side
designated. Fix the size of the right supports, then maximise the
number of constant positions in their increasing enumerations, as
above. Take \(\gamma<\beta\) strictly above all the constant values.
Every remaining position has meagre fibres.

For each \(x\) let \(E_x\) consist of all \(u\le p_x\res\gamma\)
such that
\[
 u\le d\res\gamma\quad\text{for some determined }d\in D_x .
\]
This set is open dense below \(p_x\res\gamma\). One can append the
old tail of \(p_x\) to any stronger prefix, then extend into \(D_x\)
and determine all stems. Apply \(\mix_\gamma\) to the restricted
system and the sets \(E_x\). To each new left prefix append the tail
of its chosen \(d\), and to each right prefix append the old right
tail. The stronger prefixes preserve all tail stem decisions. The
resulting left conditions belong to \(D_x\) by openness.

We need only ensure agreement on shared tail coordinates. Restrict
so that the sizes of the two tail supports and the positions occupied
by the right tail in the original right list are fixed. Every such
right position still has meagre fibres. Inject the union of all
current tail supports into \(C\), possible since there are at most
\(\cc^V\) inputs. For each pair consisting of
one left and one right tail position use Lemma~\ref{lem:separate},
with the right position as \(f\), on the images of the coordinates
under this injection. Thus the two tail supports are disjoint across all pairs
of inputs. Prefix agreement was preserved, proving \(\mix_\beta\)
at limits.

\section{The successor step}\label{sec:succ}

The aim is to find a common stem at the last coordinate. On the left
it must realise the prescribed dense sets, and on the right it must
be reachable from every retained condition. We keep the common
guards in a rank calculation. To handle the remaining guards we
pair two right inputs whose varying guards have disjoint sets of
indices. A sufficiently large next entry can then be blocked by
at most one of the two sets of varying guards.

Assume \(\mix_\gamma\) and let \(\beta=\gamma+1\).
Write \(P=P_\gamma\) and \(\dot{\A}=\dot{\A}_\gamma\).
We prove \(\mix_{\gamma+1}\) with the left side designated.
First restrict so that on each side the presence of the last
coordinate is constant, and its stem, if present, is constant.
If both sides have this coordinate the two stems must coincide.
If only one does, give the other side that stem with empty guard set
and the least possible bound function. If neither does, list the trivial
condition on both sides. These are strengthenings. Intersect each demand
with the cone below its strengthened condition.

Write the resulting conditions as
\[
 p_x=(u_x^0,\dot a_x),\qquad
 q_y=(v_y^0,\dot b_y),\qquad
 \dot b_y=(s,\dot h_y,\dot F_y),
\]
where \(s\) is the common stem of all last coordinates. The demands
\(D_x\) and the last-coordinate names in this display remain fixed.
Until the last coordinates are attached again, we refine only the
system of \(P\)-conditions on the prefixes. Denote its current
conditions by \(u_x\le u_x^0\) and \(v_y\le v_y^0\).
All uses of the induction hypothesis below are at \(\gamma\).

\subsection*{Fixed and varying guards}
Choose a \(P\)-name \(\dot j\) for an injection from \(\dot{\A}\) into
a ground ordinal \(\theta\). For instance, well order the nice
\(P\)-names for subsets of \(\omega\) and take the first index naming
each member in the extension. Apply \(\mix_\gamma\) on the right
to decide the finite set \(\dot j[\dot F_y]\) separately at each
\(y\). This is possible since a finite set of ordinals belongs to
the ground model. Restrict so that its size is a fixed \(r\), and
write the decided indices in increasing order as
\(\eta_i(y)\), \(i<r\). Maximise the number of constant positions on
a nonmeagre subset and localise. Let \(I\subseteq r\) consist of the
constant positions and \(J=r\setminus I\). Write \(H\) for the finite
set of constant values. Every map \(\eta_i\), \(i\in J\), has meagre
fibres on the current right set, hence on every subsequent restriction.

Use the same name
\[
        \dot R=\{b\in\dot{\A}:\dot j(b)\in H\}
\]
throughout the argument. This is forced to be a finite subset of
\(\dot{\A}\), even where some indices are absent from the range of
\(\dot j\). Each retained \(v_y\) forces
\[
     \dot F_y=\dot R\cup\dot E_y,\qquad
     \dot E_y=\{b\in\dot{\A}:\dot j(b)\in\{\eta_i(y):i\in J\}\}.
\]
In particular \(\dot R\) is a legitimate guard set when reasoning
under \emph{any} left prefix.

\begin{lemma}[Two copies]\label{lem:copies}
From every current prefix refinement we can obtain a system at
\(\gamma\) with the left side restricted and the right side replaced
by pairs \((y_0,y_1)\) of old right inputs, in dimension \(2e\).
The condition \(w_{y_0,y_1}\) on a pair extends both \(v_{y_0}\)
and \(v_{y_1}\) and forces
\[
       \bigl(\bigcup\dot E_{y_0}\bigr)
              \cap\bigl(\bigcup\dot E_{y_1}\bigr)
              \text{ to be finite}.
\]
Any refinement of this system projects to a refinement of the
original prefix system by retaining either copy on the right.
\end{lemma}
\begin{proof}
Restrict so that any two right stem maps agree on common coordinates,
as in Section~\ref{sec:templates}. In two copies of \(W\), we can
restrict the right set to everywhere nonmeagre sets \(Y_0,Y_1\) in
subcylinders satisfying
\[
             \eta_i[Y_0]\cap\eta_j[Y_1]=\varnothing
                         \qquad(i,j\in J).
\]
Indeed, the range of all the finitely many maps on the right set
has size at most \(\cc^V\), regardless of \(\theta\). Inject it into
\(C\). For each pair of positions apply the meagre-fibre argument of
Lemma~\ref{lem:separate} to the two copies. Here there is no bit
compatibility requirement \emph{between} copies, so we may simply
localise independently and pad to equal length. Extend the left
cylinder by zeros to that length.

Use \(Y_0\times Y_1\) in the product cylinder on the right. It is
everywhere nonmeagre there. Give each pair the common extension
whose stem map is the union of the two right stem maps. This still
agrees with every left stem map on the shared coordinates. The pair
forces that no member of \(\dot E_{y_0}\) is a member of
\(\dot E_{y_1}\), by the disjoint indices. Almost disjointness and
finiteness of the two families give the conclusion. This includes
the case \(J=\varnothing\).

In any subsequent refinement, project its right set and cylinder
onto the chosen copy. The projection is everywhere nonmeagre.
For each projected input choose one mate and retain the full
condition of the pair. It extends the original condition at the
projected input and still agrees in stem with every current left
condition on common coordinates. Compatibility of cylinders passes
to the projection as well.
\end{proof}

\subsection*{A rank for the left demands}
We adapt the rank of \cite[Section~2]{brendle} to the stems at
which a specific dense set can be met. In a \(P\)-generic extension
by \(G\) containing \(u_x^0\) let
\[
 B_x=\{t\in\Inc:\text{some determined }d\in D_x
             \text{ has }d\res\gamma\in G
             \text{ and }\st(d)(\gamma)=t\}.
\]
The condition \(d\) here is from the ground model. Every stem in
\(B_x\) extends \(s\).

\begin{lemma}\label{lem:rank}
In this extension, assign rank \(0\) to the stems in \(B_x\).
For stems \(t\supseteq s\) as yet unranked, assign rank \(\alpha\)
at stage \(0<\alpha<\omega_1\) if infinitely many immediate
successors \(t\catn\langle n\rangle\) in \(\Inc\), with
\(n\notin\bigcup R\), have already received ranks less than
\(\alpha\). Give any remaining stems the value \(\infty\).
Then \(s\) has ordinal rank.
\end{lemma}
\begin{proof}
Every last-coordinate condition \(c\) with stem \(s\) has an
extension whose stem lies in \(B_x\). Indeed, \(c\) and \(a_x\)
have a common extension by equality of stems. To see the density
assertion about \(B_x\) explicitly, fix a name for \(c\) and a prefix
in \(G\) below \(u_x^0\) forcing that it has stem \(s\). Below any
further prefix name a common last-coordinate extension, extend
the resulting two-step condition into \(D_x\), and strengthen to a
determined \(d\). The resulting prefixes are dense below the fixed
prefix, so one belongs to \(G\). The corresponding \(d(\gamma)^G\)
extends \(c\).

If \(t\) is unranked at the end, only finitely many eligible
immediate successors have ordinal rank. Otherwise the countably
many ranks of such successors would be bounded below \(\omega_1\)
and \(t\) would have received an ordinal rank. If \(s\) were
unranked, choose \(h(t)\) above those finitely many next entries
at every unranked \(t\supseteq s\), and set
\(h(s\res i)=s(i)\) for \(i<|s|\), taking arbitrary values elsewhere.
Every stem reachable from \((s,h,R)\) would then be unranked.
This contradicts the preceding paragraph.
\end{proof}

Write \(\dot B_x\) and \(\dot{\rho}_x(t)\) for the resulting \(P\)-names,
with arbitrary defaults outside the cone of \(u_x^0\).
They are defined from the original demands and the fixed \(\dot R\)
and do not change when the prefix conditions are strengthened.
By induction on the rank, each stem of ordinal rank has an extension
in \(B_x\). Each member of \(B_x\) is reachable from \(a_x\), since
the corresponding \(d\) extends \(p_x\) and \(d\res\gamma\in G\).
Reachability is inherited by initial segments extending \(s\).

\begin{samepage}
\begin{lemma}[Lifting at rank zero]\label{lem:lift}
Suppose that for a common \(t\supseteq s\) a prefix refinement has
\[
       u_x\frc t\in\dot B_x\quad\text{for every }x,\qquad
       v_y\frc t\text{ is reachable from }\dot b_y
                         \quad\text{for every }y.
\]
Then the demands at \(\gamma+1\) can be met in a system.
\end{lemma}
\end{samepage}
\begin{proof}
For each \(x\) the set of \(u\le u_x\) with
\[
     u\le d\res\gamma
       \quad\text{for some determined }d\in D_x
                     \text{ with }\st(d)(\gamma)=t
\]
is dense open below \(u_x\). Otherwise a stronger prefix would
be incompatible with every such \(d\res\gamma\), contrary to the
forced membership in \(\dot B_x\). Apply \(\mix_\gamma\) on the
left for these sets. Append the selected \(d(\gamma)\) to each new
left prefix. This gives a condition in \(D_x\) by openness.
On the right append a name for the extension of \(\dot b_y\) with
stem \(t\) given by reachability. The common last stem and the
prefix system give the desired refinement.
\end{proof}

\subsection*{Descent with one retained input}
Suppose towards a contradiction that there is no solution to the
original demands. By Lemma~\ref{lem:rank} and \(\mix_\gamma\) we
can decide \(\dot{\rho}_x(s)\) as an ordinal separately at each \(x\).
The inputs with decided rank zero form a meagre set. Otherwise we
could localise there, keep the right side by zero extension of its
cylinder, and apply Lemma~\ref{lem:lift} at \(s\). Delete those inputs.

We now have a prefix system and a common stem \(t\), initially \(s\),
with the following properties.
\begin{enumerate}
\item Each \(u_x\) decides \(\dot{\rho}_x(t)\) as a positive ordinal
\(\alpha_x\).
\item Each \(v_y\) forces that \(t\) is reachable from \(\dot b_y\).
\end{enumerate}
Neither the ordinals nor the bounds on the right need be constant.

\begin{lemma}\label{lem:descent}
From every refinement of such a system one can further refine and
find a common \(n\) such that \(t'=t\catn\langle n\rangle\in\Inc\)
satisfies the same two properties, with the new ordinal at each
retained \(x\) strictly less than \(\alpha_x\).
\end{lemma}
\begin{proof}
Apply Lemma~\ref{lem:copies} on the right. At each pair
\((y_0,y_1)\) its condition forces the existence of a natural number
\(M\) above every entry of \(t\), both \(\dot h_{y_0}(t)\) and
\(\dot h_{y_1}(t)\), and every member of
\[
              \bigl(\bigcup\dot E_{y_0}\bigr)
                      \cap\bigl(\bigcup\dot E_{y_1}\bigr).
\]
Use \(\mix_\gamma\) in the dimensions \(d,2e\) to decide a witness
on the right and restrict to one \(M\). At each left input its condition
forces, by positive rank, that there are infinitely many ways to append
\(n\notin\bigcup\dot R\) lowering the rank. Apply \(\mix_\gamma\)
on the left to decide a witness \(n>M\) and the smaller ordinal
rank. Restrict to one \(n\), leaving the ranks individual.

Apply \(\mix_\gamma\) on the paired right side to decide the statement
\(n\notin\bigcup\dot R\). Every decision must be affirmative, since
the name \(\dot R\) is the same throughout and every current right
condition is compatible with every current left condition, each of
which forces this statement. We need this decision on the right,
since compatibility alone would only rule out a negative decision by
a current right condition. Also, \(n>M\) implies that at least one
of \(\bigcup\dot E_{y_0}\) and \(\bigcup\dot E_{y_1}\) misses \(n\).
Decide a witness \(i\in\{0,1\}\) on the right by \(\mix_\gamma\)
and restrict to one \(i\). Project to copy \(i\), keeping the
strengthened pair conditions as in Lemma~\ref{lem:copies}.
Every right condition now forces that the new entry respects both
the bound and all guards, so that \(t'\) is reachable.

If the left inputs with new rank zero were nonmeagre we could
localise there and apply Lemma~\ref{lem:lift} at \(t'\), contrary to
our assumption. Delete that meagre set. This leaves both required
properties at \(t'\).
\end{proof}

Fix a parent system. To apply Lemma~\ref{lem:cover} at \(\gamma\),
use the two properties in Lemma~\ref{lem:descent} as tests. The common
integer is \(n\), restricted to \(t'=t\catn\langle n\rangle\in\Inc\).
A left prefix must decide \(\dot{\rho}_x(t')\) as
some ordinal in \((0,\alpha_x)\). A right prefix must force that
\(t'\) is reachable from \(\dot b_y\). Neither predicate depends on a
mate chosen in the proof of descent. Thus we can choose countably many
child systems whose left sets cover the parent left set modulo a
meagre set.

Repeat at every node, obtaining a countable tree of systems.
The union of all the meagre remainders is meagre. Choose a single
ground-model input \(x\) in the initial nonmeagre left set outside
this union. At each node containing \(x\) some child still contains
\(x\), so we can follow a branch retaining \(x\). Along it the
decided ordinals at \(x\) strictly decrease, which is impossible.
There is no need for a lower bound of the conditions along this
branch or for an intersection of arbitrarily chosen nonmeagre sets.
This finishes the successor step and the proof of
Theorem~\ref{thm:refine}.

\section{The bookkeeping and all final traces}\label{sec:book}

We give the bookkeeping explicitly to distinguish the sets coded
at a stage from the reals and compact sets of the final extension.
Work over GCH and use \(\lambda=\omega_2\). At each stage use
\(\QQ(\A)\) for an almost disjoint family of size at most
\(\aleph_1\) in the intermediate extension. As in
\cite[Section~2]{brendle}, arrange that all such families are
treated. We may use families with every finite union coinfinite.
A family with a cofinite finite union has no infinite set almost
disjoint from all its members and gives no nontrivial separation
requirement of this kind.

For clarity, every \(P_\eta\), \(\eta<\omega_2\), has a dense subset
of size at most \(\aleph_1\). Inductively, ccc and
\((\aleph_1)^{\aleph_0}=\aleph_1\) bound the number of nice names
for reals over such a dense subset by \(\aleph_1\). Thus CH still
holds there and the next iterand has size at most \(\aleph_1\).
A name for an enumeration of it with repetitions gives a dense
subset of the required size at the successor, by deciding the
index of a last condition. At limits use the union of the earlier
dense subsets, by finite support.

At each \(\eta<\omega_2\) there are at most
\((\aleph_1)^{\aleph_1}=\aleph_2\) lists of length \(\omega_1\) of
such real names. These suffice, allowing repetitions and handling
the empty family separately. Assign each pair of a stage \(\eta\)
and a list index to a distinct stage at or after \(\eta\), by
recursion of length \(\omega_2\) on the pairs. Enumerate the lists
for \(P_\eta\) once \(P_\eta\) is constructed. Interpret a scheduled
list as its range if eligible, using the empty family otherwise.
This conditional interpretation also handles names valid only
below a condition. Almost disjointness and the finite-union
requirement for the given family persist to its assigned stage.

We spell out the branch argument of \cite[Lemma~1.1]{brendle}
to specify the stage at which the trace is prescribed. Fix a bijection
\(c:2^{<\omega}\to\omega\), and set
\(b_x=\{c(x\res n):n<\omega\}\) for \(x\in C\).
These branches are pairwise almost disjoint and each finite union
is coinfinite. If \(S\subseteq C\) belongs to some intermediate
extension and has size at most \(\aleph_1\), the family
\(\{b_x:x\in S\}\) from that extension is scheduled at a subsequent
stage, possibly that very stage. Write \(W\) for the range of the
generic increasing sequence added there. For \(x\in S\) it meets
\(b_x\) finitely, by density of adding \(b_x\) to the guards.
For any \(x\notin S\) in the model just before that stage,
\(b_x\) has infinitely many entries outside any finite union of the
guards. From every condition one may append such an entry above
any prescribed number and the current bound. Thus \(W\) meets
\(b_x\) infinitely. The set
\[
 T_W=\{x:|W\cap b_x|<\aleph_0\}
     =\bigcup_{m<\omega}\bigcap_{n\ge m}
             \{x:c(x\res n)\notin W\}
\]
is \(F_\sigma\), and its trace on the reals present before that stage
is exactly \(S\).

Now let \(Y\subseteq X\subseteq C\) in the \emph{final} extension,
with \(|X|\le\aleph_1\). Both sets occur together at some
\(\eta<\omega_2\). Indeed, choose names for enumerations with
repetitions, treating empty sets separately. Each bit has a
countable deciding antichain, so all the supports used for both
enumerations are bounded in \(\omega_2\). Schedule the family for
\(S=Y\) from this common stage. Then \(X\cap T_W=Y\), and
membership of these points in \(T_W\) is unchanged by further
forcing. This proves \(\qz\ge\aleph_2\).

The full forcing is ccc and has density at most \(\aleph_2\), so
\(\cc\le\aleph_2\) by counting nice names in the ground model.
Finally \(\qz\le\cc\), since \(C\) has more subsets than there are
\(F_\sigma\) codes. This establishes the remaining assertion of
Theorem~\ref{thm:main}.

For this model one can also verify the obstruction without the
large-support argument in Lemma~\ref{lem:cover}. A final \(F_\sigma\)
code is a real coding a sequence of binary trees. Its nice name uses
countably many conditions, hence is supported below some
\(\eta<\omega_2\). If the final set contains \(\U^V\), then every
one of those old points already belongs to the coded set at stage
\(\eta\), by absoluteness of membership in each closed piece.
Theorem~\ref{thm:preservation} at that stage gives a point of
intersection with some \(K(y,0)\). That very point still witnesses
intersection at the end. Here \(|\eta|\le\aleph_1=\cc^V\) in \(V\). Thus for the main
consistency result the case \(I=\beta\) of Lemma~\ref{lem:cover}
suffices.

\section{A single pair for analytic and coanalytic tests}\label{sec:patterns}

The preservation theorem extends from \(F_\sigma\) sets to analytic
sets. The extra forcing in the next proof is only used to obtain a
bound in the original model.

\begin{corollary}\label{cor:analytic}
In Theorem~\ref{thm:preservation} one may take \(H\) to be any
analytic set in the extension, or any coanalytic set upward under
inclusion. In particular, if \(A\) is nonmeagre
in \(V\), no analytic family in the extension containing the old
points of \(A\) can have all its members pairwise infinitely
intersecting, including repetitions.
\end{corollary}
\begin{proof}
In \(V[G]\) for the given iteration, represent \(H\) as the projection
of a closed set \(F\subseteq C\times\omega^\omega\) coded by a tree.
Append one stage \(\QQ(\varnothing)\), with generic increasing
sequence \(d\). This sequence eventually dominates every
\(f\in\omega^\omega\cap V[G]\). Indeed the stems are unbounded in
length, and for each \(f\) we may raise the bound at any stem \(t\)
other than the proper initial segments of the current stem to at
least \(f(|t|)\).

In the further extension reinterpret the tree and project only the
branches \((x,f)\) with \(f\le^*d\). The resulting set \(H_d\) is
\(F_\sigma\), since the permitted witnesses are covered by countably
many compact boxes obtained by fixing an initial segment and bounding
the tail by \(d\). Intersecting \(F\) with the product of \(C\)
and each box gives a compact set whose projection is compact.
Every point of \(H\) from \(V[G]\) retains an old witness and so
belongs to \(H_d\).

For any \(y\in C^V\) such that \(H\cap K(y,N)=\varnothing\)
in \(V[G]\), the tree for \(F\) restricted to first coordinates
in \(K(y,N)\) is well-founded there. Its ordinal rank persists,
so \(H_d\cap K(y,N)=\varnothing\) in the further extension.
Theorem~\ref{thm:preservation} for the longer iteration supplies a
meagre \(M\in V\) containing every such \(y\). The set of these
\(y\)'s belongs to \(V[G]\), and containment in this same \(M\)
already holds there. In particular, given a nonmeagre \(A\), choose
\(N\) by localising \(A\). An analytic family containing \(A\)
with the stated intersection property would miss \(K(y,N)\) for
every old \(y\in A\), a contradiction.

Next suppose that \(H\) is coanalytic and upward under inclusion.
Apply the same auxiliary forcing and compact boxes to the analytic
set \(D=C\setminus H\), obtaining \(D_d\). In the further extension
let
\[
             E=\{x:(\exists z\in D_d)\ x\subseteq z\}.
\]
This is \(F_\sigma\) by compact projection on each piece, since
inclusion is closed. For each \(x\in A\) the tree for a witness to
\((\exists z\in D)\ x\subseteq z\) was well-founded in \(V[G]\)
by upwardness of \(H\). Hence \(E\) misses \(A\). Whenever
\(K(y,N)\) missed \(H\) in \(V[G]\) for an old \(y\), the largest
element \(\omega\setminus(y\setminus N)\) of this compact set
belonged to \(D\). It therefore belongs to \(D_d\), so the whole
reinterpreted \(K(y,N)\) is contained in \(E\). Apply the analytic
case just proved to the \(G_\delta\) set \(C\setminus E\) for the
longer iteration, and pass the bound back as before.
\end{proof}

Brendle's twisted pairs test infinite intersections with sets of
integers \cite[Section~2]{brendle}. We strengthen that test to
arbitrary families of finite patterns. For a family \(D\) of
nonempty finite subsets of \(\omega\), write
\[
 \Hit(D,z)\quad\Longleftrightarrow\quad
 (\forall k<\omega)(\exists F\in D)\ F\subseteq z\setminus k .
\]
We identify \(k\) with \([0,k)\) and write \(a\subseteq^*b\) when
\(a\setminus b\) is finite. For fixed \(D\) this test is \(G_\delta\)
in \(z\), and it is upward modulo finite, meaning that it persists
on replacing \(z\) by any \(z'\) with \(z\subseteq^*z'\).

A \emph{Luzin set} is an uncountable subset of \(C\) meeting every
meagre set in a countable set. CH yields a Luzin set of size
\(\aleph_1\) by listing the meagre Borel sets and at each countable
stage choosing a fresh point outside all sets listed so far.

\begin{theorem}\label{thm:patterns}
Assume there is a Luzin set of size \(\aleph_1\).
In the ground model there are two sequences of infinite sets
\((B_\beta:\beta<\omega_1)\) and \((C_\alpha:\alpha<\omega_1)\) such that
\begin{enumerate}
\item \(B_\xi\subseteq^* B_\beta\) and
\(B_\beta\setminus B_\xi\) is infinite whenever \(\xi<\beta\),
\item the \(C_\alpha\)'s are pairwise almost disjoint, and
\(B_\beta\cap C_\alpha\) is finite for all \(\beta,\alpha\).
\end{enumerate}
Every iteration as in Theorem~\ref{thm:preservation} forces that
for every analytic or coanalytic \(P\subseteq C\) upward under inclusion,
\[
   |\{\alpha:C_\alpha\in P\}|=\aleph_1
        \quad\Longrightarrow\quad
   (\exists\beta<\omega_1)\ B_\beta\in P .
\]
In particular, if \(\Hit(D,C_\alpha)\) holds for uncountably many
\(\alpha\), then \(\Hit(D,B_\beta)\) holds for some \(\beta\).
The codes for \(P\) and \(D\) may be new.
\end{theorem}

\begin{proof}
Use the coding \(c\), branches \(b_y\) and free ultrafilter \(\U\)
as above. For a finite binary string \(t\), let
\(\operatorname{supp}(t)=\{i<|t|:t(i)=1\}\). Define the continuous map
\[
    J(x)=\{c(t):\operatorname{supp}(t)\cap x=\varnothing\}.
\]
If \(x\cap y\ne\varnothing\) then \(J(x)\cap b_y\) is finite.
If \(x\cap y=\varnothing\) then \(b_y\subseteq J(x)\).
These two elementary facts will serve different purposes.

Take a Luzin set of size \(\aleph_1\) in \(C\). Either an uncountable
part of it belongs to \(\U\), or complementing the points outside
\(\U\) gives such a set. Close this Luzin subset of \(\U\) under
finite changes to obtain \(A\subseteq\U\). It is still Luzin as a
countable union of homeomorphic copies under bit flips. It is
everywhere nonmeagre by invariance under finite changes.
Enumerate \(A=\{x_\beta:\beta<\omega_1\}\). We construct
\(T_\beta=\omega\setminus B_\beta\) and distinct \(y_\beta\in\U\)
with \(C_\beta=b_{y_\beta}\cap T_\beta\) infinite. Require each
\(T_\beta\) to contain codes of arbitrarily long extensions of every
binary string. In addition, require
\[
 \begin{split}
 T_\beta&\subseteq^* T_\xi\quad(\xi<\beta),\qquad
 T_\beta\subseteq\omega\setminus J(x_\beta),\\
 C_\xi&\subseteq^* T_\beta\quad(\xi<\beta).
 \end{split}
\]

At stage \(\beta\) put \(L_0=\omega\setminus J(x_\beta)\) and list
the preceding \(T_\xi\)'s in the remaining positions of
\((L_i:i<\omega)\), using repetitions or filling vacant positions
with \(\omega\). Each finite intersection contains codes of arbitrarily
long extensions of every string. Indeed, first extend the string to
take value \(1\) at some position in \(x_\beta\). After this, the
latest of the finitely many preceding \(T_\xi\)'s, if any, suffices
up to finitely many exceptions. Enumerate all finite binary strings
with infinite repetition. At step \(i\) choose a fresh code in
\(\bigcap_{j\le i} L_j\) extending the current string, of length at
least \(i\). The resulting set is almost contained in each \(L_j\).

Every earlier \(C_\xi\) is almost contained in every \(L_j\).
For \(L_j=T_\eta\) with \(\eta\le\xi\) use
\(C_\xi\subseteq T_\xi\subseteq^* T_\eta\), and for \(\eta>\xi\)
use the requirement imposed at stage \(\eta\). For \(L_0\)
use \(y_\xi\cap x_\beta\ne\varnothing\).
List the earlier \(C_\xi\)'s as \(Z_i\), with repetitions if needed,
and add \(Z_i\cap\bigcap_{j\le i}L_j\) for each \(i\), skipping this
step if there are none. The enlarged set is still almost contained
in each \(L_j\), since only finitely many earlier additions can
contribute exceptions to \(L_j\) and each contributes finitely many.
All choices and additions lie in \(L_0\) without exceptions.

To ensure strict increase of the complements, remove the codes of an
infinite antichain of strings in this enlarged set. Such an antichain
is obtained by taking one extension of each \(0^i1\). This removes
at most one point from any branch and leaves arbitrarily long
extensions of every string. Indeed, if a removed string extends a
given string, all its proper extensions escape the antichain.
Call the result \(T_\beta\). Almost all the removed codes belong
to each earlier \(T_\xi\), as required. Also \(B_\beta\) is infinite
since \(J(x_\beta)\) contains every code of an all-zero string
and \(J(x_\beta)\subseteq B_\beta\).

The set of \(y\) with \(|b_y\cap T_\beta|=\aleph_0\) is comeagre.
For each \(k\), having a prefix of length at least \(k\) coded in
\(T_\beta\) is dense open. Choose a fresh \(y_\beta\in A\) in this
comeagre set and put \(C_\beta=b_{y_\beta}\cap T_\beta\).
Distinct branches meet finitely, and \(C_\alpha\subseteq^* T_\beta\)
for every \(\alpha,\beta\), as required. The chosen \(y_\beta\)'s
form a Luzin set in \(V\).

Pass to any of the indicated forcing extensions. Let \(P\) be
analytic or coanalytic, upward under inclusion, and suppose \(B_\beta\notin P\)
for every \(\beta\). By continuity of \(J\) the set
\[
               H=\{x\in C:J(x)\notin P\}
\]
is analytic or coanalytic. It is upward under inclusion because
\(J\) reverses inclusion. Also \(H\) contains every old point of \(A\),
since \(J(x_\beta)\subseteq B_\beta\). If \(C_\alpha\in P\), every
\(x\in K(y_\alpha,0)\) satisfies
\(C_\alpha\subseteq b_{y_\alpha}\subseteq J(x)\).
Thus \(H\cap K(y_\alpha,0)=\varnothing\).
By Corollary~\ref{cor:analytic} with this \(A\) and \(N=0\),
all such \(y_\alpha\)'s lie in a single ground-model meagre set.
Its ground-model intersection with the Luzin set is countable and
remains countable. No preservation of the Luzin property in the
extension is needed. For the finite-pattern case use
\(P=\{z:\Hit(D,z)\}\), for which \(H\) is already \(F_\sigma\).
\end{proof}

For each name \(\dot P\) forced to be analytic or coanalytic and upward
under \emph{almost} inclusion, there
is even a single \(\delta<\omega_1\) in \(V\) such that
\[
   \mathbf 1\frc
       (\forall\alpha\in[\delta,\omega_1))\quad
          (C_\alpha\in\dot P\ \Longrightarrow\ B_\delta\in\dot P).
\]
Indeed, in the extension either some \(B_\beta\) works or the
successful \(C\)-indices are bounded. Once a bound works, every
larger countable ordinal works, by almost inclusion. Take the
supremum of the bounds decided along a countable maximal antichain.

\clearpage
\section{Second-countable spaces}\label{sec:top}

To avoid a conflict of notation, write \(\qone,\qtwo\) for the two
topological cardinals of Banakh and Bazylevych \cite{bbz}. For
\(i=1,2\), the cardinal \(\mathfrak q_i^{T_i}\) is the least size
of a second-countable \(T_i\) space with a subset that is not
\(F_\sigma\) in that space. Write \(\ap\) for the least size of
an almost disjoint family of infinite subsets of \(\omega\) with
a subfamily that cannot be picked out by infinite intersection with
a single subset of \(\omega\).

\begin{corollary}\label{cor:top}
In the model of Theorem~\ref{thm:main},
\[
            \qone=\aleph_1<\ap=\qtwo=\qz=\aleph_2 .
\]
This gives a negative answer to \cite[Problem~34(2)]{rod} and to
\cite[Problem~11(3)]{bbz}, and a positive answer to
\cite[Problem~11(4)]{bbz}.
\end{corollary}
\begin{proof}
Use the witness \(A,\K\) from the proof of Theorem~\ref{thm:main}.
Adjoin to \(A\) a point \(b_K\) for each \(K\in\K\), assigning
distinct codes \(r_K\in C\). Give the resulting set \(X\) the topology
with subbase
\[
 (A\cap U)\cup\{b_K:K\subseteq U\},\qquad
 A\cup\{b_K:r_K(n)=i\},
\]
where \(U\) ranges over the clopen subsets of \(C\), \(n<\omega\)
and \(i<2\). This subbase is countable. Clopen sets distinguish two
points of \(A\), and separate an old point from a disjoint compact
set in either direction. The codes distinguish distinct added points
in both directions. Thus \(X\) is second-countable and \(T_1\).

If \(S\subseteq A\) is closed in \(X\), its closure in \(C\)
misses every \(K\in\K\). Indeed a basic neighbourhood of \(b_K\)
disjoint from \(S\) has trace \(A\cap U\) on \(A\) for a clopen
\(U\supseteq K\). A representation of \(A\) as an \(F_\sigma\) set
in \(X\) would therefore yield, by taking closures in \(C\), an
\(F_\sigma\) hull of \(A\) missing \(\bigcup\K\). This proves the
claim about \(\qone\), since countable \(T_1\) spaces have only
\(F_\sigma\) subsets.

For \(\ap\), given a partition of a small almost disjoint family,
schedule the side to be met finitely at a stage after the partition
has appeared. If the other side is nonempty, each of its members is
infinite outside every finite union of the scheduled side. As in
Section~\ref{sec:book}, the generic range meets all those members
infinitely. An empty other side is trivial. Hence
\(\ap\ge\aleph_2\), as in \cite[Theorem~2.4]{brendle}.
Finally \(\ap\le\qtwo\) by \cite[Theorem~14]{rod} and
\(\qtwo\le\qz\) by considering subspaces of \(C\).
\end{proof}

\end{document}